\documentclass{article}
\usepackage{pgfplots}
\pgfplotsset{compat = newest}
\usetikzlibrary{positioning, arrows.meta}
\usepgfplotslibrary{fillbetween}

\usepackage{hyperref}
\usepackage{indentfirst}
\usepackage{amsmath}
\usepackage{mathtools}
\usepackage{amsfonts}
\usepackage{amssymb}
\usepackage{mathrsfs}
\usepackage[overload]{empheq}
\usepackage{systeme}
\usepackage{array}
\usepackage{dsfont}
\usepackage{emptypage}

\usepackage{graphicx}
\usepackage{tikz}
\usepackage{subcaption}

\usepackage{epstopdf}
\usepackage{accents}
\usepackage{dsfont}
\usepackage{geometry}
\usepackage{multicol}
\usepackage{changepage}
\usepackage{tabularx}
\usepackage{amsthm}
\usepackage{palatino}
\usepackage{wrapfig}

\usepackage{mwe}
\usepackage{afterpage}

\theoremstyle{plain}
\newtheorem{theorem}{Theorem}[section]

\newtheorem{lemma}[theorem]{Lemma}

\theoremstyle{definition}
\newtheorem{definition}{Definition}[section]

\newtheorem*{ques}{Question}

\theoremstyle{remark}
\newtheorem{remark}{Remark}[section]

\newcommand{\N}{\mathbb{N}}

\newcommand{\R}{\mathbb{R}}

\newcommand{\loc}{\mathrm{loc}}
\usepackage{afterpage}
\usepackage{enumitem}
\usepackage{tikz}

\DeclareMathOperator{\F}{\mathcal{F}}
\renewcommand{\H}{\mathcal{H}}

\DeclareMathOperator{\I}{\mathcal{I}}

\DeclareMathOperator{\coenv}{co}
\DeclareMathOperator{\diam}{diam}

\title{Uniqueness  and convexity of liquid drops in the large mass regime}
\author{
  Isacco Bagagiolo\thanks{Faculty of Mathematics, University of Vienna, Oskar-Morgenstern-Platz 1, 1090 Vienna, Austria \\ e-mail: \texttt{isacco.bagagiolo@univie.ac.at}} \and
  Guido De Philippis\thanks{Department of Mathematics, University of Padova, Via Trieste 63
Padova, Veneto, 35121
IT
\\
e-mail: \texttt{guido@math.unipd.it}}
  \and
  Michael Goldman\thanks{LAMA, CNRS, Universit\'e Gustave Eiffel, Universit\'e Paris-Est Cr\'eteil 5 boulevard Descartes, 77454 Marne-la-Vall\'ee, France\\
e-mail: \texttt{michael.goldman@cnrs.fr}}
}
\date{}

\begin{document}

\maketitle
\begin{abstract}
    We establish uniqueness of unconstrained minimizers of the energy $\mathcal{F}=P+\int g$ with $g$ strictly convex by extending the two point function approach introduced by the second and third authors. As a  result, we obtain a new proof of convexity and uniqueness of volume constrained minimizers of $\mathcal{F}$ in the large mass regime.
\end{abstract}
\section{Introduction}
The description of liquid drops or crystals at equilibria under the action of an external potential is usually given by the shape of volume constrained minimizers of the free energy
\[\F(E)\coloneq \int_{\partial^*E}\Phi(\nu_E)d\H^{d-1}+\int_Eg,\]
see \cite{hoffman1972vector}.  We consider minimizers in the class of sets of finite perimeter, in particular, for \(E\) set of finite perimeter, \(\partial^*E\) denotes the reduced boundary and \(\nu_E\) the (measure-theoretic) outer normal, \cite{Maggi}. The function \(\Phi:\R^d\to \R\) is a convex, one-homogeneous and positive function which describes the surface tension and the potential \(g:\R^d\to \R\) accounts for external forces. For simplicity we restrict ourselves to the isotropic case i.e. \(\Phi(\nu)=1\) but our results directly extend to the class of  smooth anisotropies studied in \cite{DePGol18}.

This energy functional as well as variants has  received considerable attention, see e.g.  \cite{DePGol18,FM11,McCann98,Bes23,Cesaroni2017,CesaroniNovaga2018} and the references therein.

In this note we consider the constrained family of variational problems
\begin{equation}\tag{\(P_V\)}\label{eq:con}
 \min_{|E|=V} \F(E)
\end{equation}
together with  the unconstrained one:
\begin{equation}\tag{\(P\)}\label{eq:unc}
     \min_{E} \F(E).
    \end{equation}
    We also define the ``isoperimetric profile'' as
    \[
\I(V)\coloneq\min_{|E|=V} \F(E)
    \]
The above problems  appear in various  contexts, for instance:
\begin{itemize}
    \item[-] When \(g\) takes only the values \(0\) and \(\infty\), \eqref{eq:con} reduces to studying the isoperimetric problem in  \(\{g<\infty\}\), see \cite{AlterCasellesChambolle2005}.
    \item[-] The problem \eqref{eq:unc} appears as one step of the Almgren, Taylor and Wang approximation of the (anisotropic) mean curvature flow (see \cite{almgren1993curvature}). There \(g=d(\cdot,E_{k-1})\) is the signed distance from the \((k-1)\)-th step of the scheme.
\end{itemize}


A celebrated question attributed to  Almgren is the following (see \cite{McCann98}):

\begin{ques}[Almgren]
    Let \(E\) be a minimizer of \eqref{eq:con} or \eqref{eq:unc} and let \(g\) be convex. Is it true that \(E\) is convex?
\end{ques}

While this question is settled for \(d=2\) as a consequence of \cite{McCann98,DePGol18}, the higher dimensional case is still open in full generality. Convexity is known for small volumes, see \cite{FM11} and it is folklore that it also holds for large volumes as a consequence of the approach introduced in \cite{CC06} to study the evolution by (anisotropic) mean-curvature flow of convex sets. The aim of this note  is to give a new proof of the latter  result building on the approach of \cite{DePGol18} which established connectedness of minimizers for every volume.


To state our main result, let us denote by  \(E_0\) be  the Cheeger set of \(\F\), that is the minimizer of:
\[
\min_{E} \frac{1}{|E|} \left(P(E) + \int_E g\right),
\]
see Lemma \ref{lem:existgroundstate} for its  existence and uniqueness, and we  let \(V_0=|E_0|\).

\begin{theorem}\label{large mass convexity}
    Let \(g\in C^{1,\alpha}(\R^d)\) be coercive and strictly convex. For all \(V\geq V_0\), \eqref{eq:con} admits a unique minimizer, which is convex.
   \end{theorem}

As in the strategy from \cite{CC06}, the idea is that for large mass there should be a Lagrange multiplier \(\lambda=\lambda(V)\) and thus the original problem \eqref{eq:con} becomes equivalent to the unconstrained minimization problem
\begin{equation}\tag{\(\mathcal{P}_\lambda\)}\label{eq:mult}
    \min_E P(E)+\int_E(g-\lambda),
\end{equation}
for which we know by \cite{DePGol18} that minimizers are convex. The new ingredient here is to obtain also uniqueness. Up to translating \(g\) by \(\lambda\) we are thus led to prove:

\begin{theorem}\label{DPG3}
    Assume \(g\in C^{1,\alpha}(\R^d)\) is coercive and strictly convex. Then \eqref{eq:unc} admits at most one minimizer of positive volume. In particular, if \(\min_E \F(E)<0\), then \eqref{eq:unc} admits a unique minimizer.
\end{theorem}

Let us point out that since we know that the minimizers of \eqref{eq:unc} are convex they are automatically also smooth, see \cite{DePGol18}. In particular we will simply write \(\partial E\) for their boundaries.

The proof of Theorem \ref{DPG3} goes along similar lines to the one of \cite{DePGol18}, using a two-point function approach but applied to two nested sets. Indeed, if \(E\) and \(F\) are two minimizers, by submodularity of the perimeter
\[P(E\cup F)+P(E\cap F)\leq P(E)+P(F)\]
and by modularity of the potential energy, both \(E\cap F\) and \(E\cup F \) are minimizers. Hence we may assume without loss of generality that \(E\subset F\).  We   consider for such sets  the two-point function,
\[S_E^F(x)=\sup_{y\in \partial F}\langle\nu_E(x),y-x\rangle, \quad \quad x\in \partial E.\]
 This extends the two-point function defined in  \cite{DePGol18} where only the case \(E=F\) was considered.  As we will show  in Section \ref{Two Point Function}
\[S_E^F(x)=0 \quad \iff \quad x\in \partial E\cap \partial \coenv F,\]
where \(\coenv F\) denotes the convex envelope of \(F\). In particular,
\[S_E^F\equiv 0 \quad \iff \quad E\equiv F \quad \text{and they are both convex.}\]
Of course \(S_E\) satisfies the above conditions with \(F=E\). Let us point out that in order to apply the minimum principle as in \cite{DePGol18} we need that \(\partial E\cap \partial \coenv F \neq \varnothing\) which is obviously true when \(E=F\) but that we can only prove in general if \(g\) is strictly convex. To prove that \(S_E^F\equiv 0\), we  adapt the arguments from   \cite{DePGol18} to show that \(S_E^F\) induces a strictly negative second variation of the energy,  contradicting the minimality.

To prove Theorem \ref{large mass convexity} the idea is to consider the function

\[[\lambda_0,\infty)\ni \lambda \quad \mapsto \quad V(\lambda)\coloneq |E_\lambda|,\] where \(E_\lambda\) is the unique minimizer of \eqref{eq:mult}, and \(\lambda_0\in\R\) is the  multiplier corresponding to \(E_0\). We show that
\begin{enumerate}[label=(\roman*)]
    \item \(V\) is strictly increasing,
    \item \(V\) is continuous,
    \item \(V\to \infty\) as \(\lambda \to \infty\).
\end{enumerate}
At this point is is clear that for any \(V\geq V(\lambda_0)\) there exists a unique multiplier \(\lambda \geq \lambda_0\) such that \eqref{eq:con} is equivalent to \eqref{eq:mult}, hence for \(V\geq V(\lambda_0)\) there exists a unique minimizer to \eqref{eq:con}, and the unique minimizer is convex.

The paper is structured as follows: In Section \ref{Two Point Function} we present the two-point function and prove some key properties. In Section \ref{main results} we present the proofs to our main results.


\section{Preliminaries} \label{Preliminaries}
We refer to \cite{DePGol18} for the notation from differential geometry that we will use. In particular, we write \(H_E\) for the mean curvature and \(A_E\) for the second fundamental form of \(E\). We take the convention for which \(A_E\ge 0\) for  a convex set.

We recall the general properties satisfied by solutions to \eqref{eq:con} and \eqref{eq:unc} (see \cite{DePGol18} and the references therein for the proofs).

\begin{theorem}\label{thm:prelim}
    Let \(g\in C^{1,\alpha}(\R^d)\) be coercive and convex, \(\alpha \in (0,1)\). Then, for any \(V\in(0,\infty)\), \eqref{eq:con} (respectively \eqref{eq:unc}) admits a solution \(E\) and
    \begin{enumerate}
        \item \(E\) is equivalent to an open and bounded set.
        \item If \(E\) minimizes \eqref{eq:unc}, it is convex and of class  \(C^{3,\alpha}\).
        \item If instead \(E\) is a minimizer of  \eqref{eq:con}, then the reduced boundary \(\partial^*E\) is a (relatively open) hypersurface of class \(C^{3,\alpha}\) and, denoting by \(\Sigma\coloneq \partial E\setminus \partial^*E\) the singular set of \(E\), we have
        \[\H^{d-8+\varepsilon}(\Sigma)=0, \quad \forall \varepsilon>0.\]
        \item There exists \(\lambda \in \R\) such that
        \begin{equation}\label{strong1}
            H_E+g=\lambda, \quad \forall x\in \partial^*E \quad \quad(\text{respectively}\quad H_E+g=0).
        \end{equation}
        \item The following stability inequality holds
        \begin{equation}\label{stab}
        \begin{split}
            \int_{\partial E}|\nabla_E \zeta|^2+(\partial_\nu g-|A_E|^2)\zeta^2 d\H^{d-1} \geq 0, \quad \forall \zeta \in C^1_c(\partial^*E), \textstyle{\int_{\partial E}\zeta=0}, \\
            (\text{respectively}\quad\forall\zeta \in C^1_c(\partial^*E)).
        \end{split}
        \end{equation}
        \item The following outward-minimizing property holds:
        \begin{equation}\label{outmin}
            P(E)\leq P(F), \quad \forall F\supset E.
           \end{equation}
           In particular \(H_E\ge 0\).
    \end{enumerate}
\end{theorem}





\section{The two-point function} \label{Two Point Function}
\subsection{Properties of the two-point function}
\begin{wrapfigure}{r}{0.42\textwidth}
\vskip -2.05cm
\centering
\begin{tikzpicture}[scale=0.95, >={Stealth[length=4pt]}]
  \filldraw[thick, fill=gray!15]
    plot [smooth cycle, tension=0.55] coordinates {
      (2.800,0.000) (2.705,0.466) (2.425,0.900) (1.980,1.273) (1.400,1.559) (0.725,1.739)
      (0.000,1.800) (-0.725,1.739) (-1.400,1.559) (-1.980,1.273) (-2.425,0.900) (-2.705,0.466)
      (-2.800,0.000) (-2.705,-0.466) (-2.425,-0.900) (-1.980,-1.273) (-1.400,-1.559) (-0.725,-1.739)
      (-0.000,-1.800) (0.725,-1.739) (1.400,-1.559) (1.980,-1.273) (2.425,-0.900) (2.705,-0.466)
    };
  \filldraw[thick, fill=gray!40]
    plot [smooth cycle, tension=0.55] coordinates {
      (2.800,0.000) (2.705,0.466) (2.279,0.846) (1.505,0.967) (0.770,0.857) (0.551,1.321)
      (0.000,1.692) (-0.725,1.739) (-1.400,1.559) (-1.980,1.273) (-2.425,0.900) (-2.705,0.466)
      (-2.800,0.000) (-2.705,-0.466) (-2.425,-0.900) (-1.980,-1.273) (-1.400,-1.559) (-0.725,-1.739)
      (-0.000,-1.746) (0.652,-1.565) (1.176,-1.309) (1.782,-1.146) (2.352,-0.873) (2.705,-0.466)
    };
  \node at (-0.9,-0.6) {\(E\)};
  \node at (2.75,1.35) {\(F\)};
  \fill (-2.425,0.900) circle (1.3pt);
  \draw[->] (-2.425,0.900) -- (-2.946,1.368) node[above] {\footnotesize\(\nu_E=\nu_F\)};
  \node[below right] at (-2.425,0.900) {\footnotesize\(x_1\)};
  \node at (-1.2,0.2) {\footnotesize\(S_E^F(x_1)=0\)};
  \draw[dashed] (0.770,0.857) -- (1.400,1.559);
  \draw[->] (0.770,0.857) -- (0.979,1.420) node[left=-1pt] {\footnotesize\(\nu_E\)};
  \fill (0.770,0.857) circle (1.3pt);
  \node[below=1pt] at (0.770,0.857) {\footnotesize\(x_2\)};
  \fill (1.400,1.559) circle (1.3pt) node[above right=-1pt] {\footnotesize\(y\)};
  \node at (1.25,0.15) {\footnotesize\(S_E^F(x_2)>0\)};
\end{tikzpicture}
\caption{\small \(S_E^F(x)=0 \Leftrightarrow x\in \partial\coenv F\cap \partial^*E\).}
\label{fig:2pf}
\vskip -0.6cm
\end{wrapfigure}

We now introduce the two-point function and present some general results on it. This will be the key tool to address questions concerning convexity and connectedness outside the small mass regime.

\begin{definition}
    Let \(E,F\) be two compact sets of finite perimeter, \(E \subseteq F\).
    We define \(S_{E}^F:\partial ^*E\to \R_{\geq 0}\) as follows:
    \[S_E^F(x)\coloneq \max_{y\in\partial F} \langle\nu_E(x),y-x\rangle.\]
\end{definition}

\noindent Note that the above maximum is attained since \(F\) is compact. Moreover the function \(S_E^F\) is the supremum of a collection of locally-uniformly \(C^2\) functions, hence it is locally Lipschitz. It describes how any point of \(\partial^*E\) is close to \(\partial \coenv F\), hence to \(\partial F\), where \(\coenv F\) denotes the convex envelope of \(F\). Indeed,

\begin{lemma}\label{2point}
    Let \(E\subseteq F\) be compact sets of finite perimeter, \(\bar x\in\partial^*E\). Then \(S_E^F(\bar x)=0\) if and only if \(\bar x\in \partial \coenv F\) (see Figure \ref{fig:2pf}, where by simplicity we have chosen \(F\) such that \(F=\coenv F\)). Moreover, if \(\bar x\in\partial ^*E\cap \partial \coenv F\) then \(\bar x\in \partial^*F\) and \(\nu_F(\bar x)=\nu_E(\bar x)\).
\end{lemma}
\begin{remark}\label{convexenvelopermk}
    Note that if \(E\subseteq F\) and \(\bar x\in \partial E\cap \partial \coenv F\), then \(\bar x\in\partial F\). Indeed, since \(E \subseteq F\subseteq \coenv F\), if \(\bar x\in \partial E\cap \partial \coenv F\) then \(\bar x\in F\). By contradiction, if \(\bar x\notin \partial F\) we would have \(\bar x \in \mathring{F}\), hence \(B(\bar x,r)\subseteq F\subseteq \coenv F\) which can't be true because \(\bar x \in \partial \coenv F\).
\end{remark}
\begin{proof}[Proof of Lemma \ref{2point}]
    \emph{Step 1.} \quad We first prove the lemma for \(F=E\), and write \(S_E^E=S_E\). Recall that  \(\partial \coenv E\) can be characterized as
    \[\partial\coenv E\coloneq \{x\in \coenv E:\exists p\in \mathbb{S}^{d-1}:\langle p,y-x\rangle \leq 0, \forall y\in E\}.\]
    If \(\bar x\in \partial ^*E\) and \(S_E(\bar x) \leq 0\), then
    \[\langle\nu_E(\bar x),y-\bar x\rangle \leq 0, \quad \forall y\in E.\]
    Indeed, if that were not the case, the function
    \(f(y)\coloneq \langle\nu_E(\bar x),y-\bar x\rangle\) would attain its maximum in at a point \(\bar y \in \mathring{E}.\) Let \(B(\bar y,r)\subset E\). Then we have
    \[f\left(\bar y+\frac{r}{2}\nu_E(\bar x)\right)=\langle\nu_E(\bar x),\bar y-\bar x\rangle + \frac{r}{2}=f(\bar y)+\frac{r}{2}>f(\bar y), \] which is a contradiction. So we have obtained that \(\Pi_E(\bar x)=\{y\in \R^d:\langle \nu_E(\bar x),y-\bar x\rangle \leq 0\}\) is a support half-space for \(E\) at \(\bar x\), that is \(E\subset \Pi_E(\bar x)\), hence \(\bar x \in \partial \coenv E \cap \partial^*E\).
    Conversely, if \(\bar x \in\partial\coenv E\cap\partial^*E\), by regularity, the only support half-space of \(E\) at \(\bar x\) can be \(\Pi_E(\bar x)\), hence \(S_E(\bar x)\leq 0\).

    \emph{Step 2.} \quad Let \(F\) be now  a general compact set of finite perimeter containing \(E\) and let \(\bar x\in \partial^*E\). Assume first that \(\bar x\notin\partial \coenv F\). Then the half-line
    \[L_E(\bar x) =\{x\in \R^d:x=\bar x+t\nu_E(\bar x), t\geq 0\}\] intersects \(\partial \coenv F\) at exactly one point \(\bar y=\bar x+\bar t\nu_E(\bar x)\), \(\bar t >0\). Then
    \[S_E^F(\bar x)=\max_{y\in \coenv F}\langle\nu_E(\bar x),y-\bar x\rangle\geq \langle\nu_E(\bar x),\bar y-\bar x\rangle = \bar t\langle \nu_E(\bar x),\nu_E(\bar x)\rangle = \bar t>0,\]
    where we used that the maximum of a linear function on the compact set \(F\) is attained on \(\partial F\) and coincides with its maximum on \(\coenv F\).
    Assume now that \(\bar x \in \partial \coenv F\). It is enough to show that \(\bar x\in \partial^*F\) and \(\nu_E(\bar x)=\nu_F(\bar x)\). Indeed then we could apply Step 1 to the set \(F\).
    By convexity of \(\coenv F\) there exists \(p\in \mathbb{S}^{d-1}\), such that
    \[\langle p,y-\bar x\rangle \leq 0, \quad \forall y \in \coenv F,\]
    in particular \(\Pi=\{y\in \R^d:\langle p,y-\bar x\rangle\leq 0\}\) is a support half-space for \(F\) at \(\bar x\). Then it is also a support half-space for \(E\) at \(\bar x\), but since \(\bar x \in \partial^*E\) we have that \(p=\nu_E(\bar x)\), which gives \(\nu_F(\bar x)=\nu_E(\bar x)\) and in particular \(\bar x \in \partial^*F\). By Step \(1\) since \(\bar x \in \partial^*F\cap \partial \coenv F\) we have \(S_E^F(\bar x)=S_F(\bar x)=0\).
\end{proof}

Actually, if \(E\) is regular enough we can obtain a stronger result.

\begin{lemma}\label{2pointbis}
    Let \(E,F\) be as in the previous lemma and assume that \(\partial E\) is  \(C^1\). Then the following two conditions are equivalent
    \begin{enumerate}
        \item \(S_E^F \equiv 0\).
        \item \(\partial E=\partial \coenv F = \partial F\), in particular \(E\) is convex and \(E=F\).
    \end{enumerate}
\end{lemma}

\begin{proof}
    Of course the implication \((2.\implies 1.)\) is immediate.\\
    On the other hand, if \(S_E^F\equiv 0\), by Lemma \ref{2point} and Remark \ref{convexenvelopermk} we have \(\partial E\subseteq \partial F\). Assume that there exists a point \(\bar x\in \coenv F\setminus E\). Then \(d(\bar x,\partial E)=\delta >0\). In particular there exists a point \(\bar y\in \partial E\) of minimum distance from \(\bar x\). \\
    Consider a local parametrization \(\varphi:U\to V\subset \partial E\), with \(V\) neighborhood of \(\bar y\), \(\bar u\in U\) such that \(\varphi (\bar u)=\bar y\).
    We have that
    \[\langle \nu_E(\bar y)\rangle=\left\langle \frac{\partial \varphi}{\partial u_1}\bigg|_{u=\bar u},\dots,\frac{\partial \varphi}{\partial u_{d-1}}\bigg|_{u=\bar u}\right\rangle^\perp.\]
    Define \(d(u)\coloneq |\varphi(u)-\bar x|^2.\)
    Then \(d\) is of class \(C^1\), it attains its minimum at \(\bar u\) and in particular
    \[d(\bar u)=\delta^2=d(\bar x,\partial E)^2.\]
    By minimality we have
    \(0=\nabla d(\bar u)=(\nabla\varphi(\bar u))^* (\varphi(\bar u)-\bar x)\), therefore
    \[\left\langle \frac{\partial \varphi}{\partial u_j},\bar y-\bar x\right\rangle=0, \quad \forall j=1,\dots d-1,\]
    hence \(\bar x-\bar y=\delta\nu_E(\bar y)\), which gives
    \[S_E^F(\bar y)=\max _{x\in \partial F}\langle\nu_E(\bar y),x-\bar y\rangle =\max _{x\in \coenv F}\langle\nu_E(\bar y),x-\bar y\rangle \geq \langle \nu_E(\bar y),\bar x-\bar y\rangle = \delta>0,\]
    where we used that the maximum of a linear function on the compact set \(F\) is attained on \(\partial F\) and coincides with its maximum on \(\coenv F\). This is
    a contradiction. Therefore we obtain that \(\partial E=\partial \coenv F\), in particular \(E\) is convex and \(E=F\).
\end{proof}
Of course if one assumes from the start that \(E=F\), \(E\) with smooth boundary one has that \(S_E\equiv 0\) if and only if \(E\) is convex.

\subsection{The key computation}
The aim of the following sections is to show that when \(E\) and \(F\) are minimizers of \eqref{eq:unc}, we have \(S_E^F\equiv 0\). The following lemma is the key computation in \cite{DePGol18}, adapted to the functions \(S_E^F\). With a slight abuse of notation we set
\[S_E^F(x,y)\coloneq \langle\nu_E(x),y-x\rangle, \quad x\in \partial^*E,y\in \partial F.\]
Denote by \(L\) the Jacobi operator on \(E\) that is
\[Lu = \Delta_Eu + |A_E|^2u, \quad u\in C^2(\partial E\setminus \Sigma)\]
Even though we will apply this result to smooth sets, since it might be useful in other contexts we state it in full generality.
\begin{lemma}\label{keycompt}
    Let \(E,F\) be two compact sets of finite perimeter such that \(\partial^*E, \partial^*F\) are \(C^{3,\alpha}\) hypersurfaces which are relatively open and dense respectively in \(\partial E\) and \(\partial F\). Let \(\bar x\in \partial^*E\) and assume that the supremum in \(S_E^F(\bar x)\) is attained at a point in \(\partial^*F\), that is \(S_E^F(\bar x)=S_E^F(\bar x,\bar y)\), \(\bar y\in\partial ^*F\). Then
    \begin{equation}\label{Jacobi1}
        LS_E^F(\bar x)\geq H_E(\bar x)-H_F(\bar y)+\langle \nabla H_E(\bar x),\bar y-\bar x\rangle
    \end{equation}
    in viscosity sense, that is, for all \(\varphi \in C^2(\partial E\setminus \Sigma)\) such that \(\varphi(x)-S_E^F(x)\geq \varphi(\bar x)-S_E^F(\bar x)=0\) for all \(x \in \partial E\setminus \Sigma\) then
     \begin{equation}\label{Jacobi2}
        L\varphi(\bar x)\geq H_E(\bar x)-H_F(\bar y)+\langle \nabla_E H_E(\bar x),\bar y-\bar x\rangle.
    \end{equation}
\end{lemma}

\begin{proof}
 We only sketch the proof since the scheme is the same as in \cite{DePGol18}, Lemma 3.2. Throughout the proof we adopt Einstein's summation convention on double indices.

    Let \(\{\tau_i^x\}_{i=1}^{d-1}\subset T_{\bar x}\partial^*E\), \(\{\tau_j^y\}_{j=1}^{d-1}\subset T_{\bar y}\partial^*F\) be two local orthonormal frames around \(\bar x\) and \(\bar y\) such that
    \[\langle\tau_i^x,\tau_j^x \rangle =\delta_{ij}, \quad \langle\tau_i^y,\tau_j^y\rangle=\delta_{ij}, \quad \nabla_{\tau_i^x}\tau_j^x=0=\nabla_{\tau_i^y}\tau_j^y.\]
    With a slight abuse of notation we identify \(\tau_i^x,\tau_i^y\) with \((\tau_i^x,0),(0,\tau_i^y)\in T_x\partial E\times T_y\partial F\).

    Let \(A,B\) be the second fundamental forms respectively of \(\partial^*E\) around \(\bar x\) and of \(\partial^*F\) around \(\bar y\), and set
    \[A_{ij}(\bar x)=A(\bar x)[\tau_i^x,\tau_j^x], \quad B_{ij}(\bar y)\coloneq B(\bar y)[\tau_y^i,\tau_y^j].\]
 Let \(\varphi \in C^2(\partial E\setminus \Sigma)\) be such that for all \(x\in \partial ^*E\)
    \[\varphi(x)-S(x)\geq \varphi(\bar x)-S(\bar x)=0,\]
    where we have set \(S=S_E^F\). Recall that we are assuming that \(S(\bar x)=S(\bar x,\bar y)\), with \(\bar y \in \partial^*F\). Then in particular \((\bar x,\bar y)\) is a minimum point for the function
    \[G(x,y)\coloneq \varphi(x)-S(x,y), \quad x\in\partial^*E,y\in \partial F,\] which is of class \(C^2\) in a neighborhood of \((\bar x,\bar y)\). Then
    \begin{equation}\label{1storder}
        \begin{split}
            0&=\nabla_i^xG(\bar x,\bar y)=\nabla_i^x\varphi(\bar x)-\nabla_i^xS(\bar x,\bar y),\\
            0&= \nabla_i^yG(\bar x,\bar y)=-\nabla_i^yS(\bar x,\bar y).
        \end{split}
    \end{equation}
    As in \cite{DePGol18} we obtain
    \begin{equation}\label{gradS}
        \begin{split}
            \nabla_i^x S(x,y)&=A_{ik}(x)\langle\tau_x^k(x),y-x\rangle, \\
            \nabla_i^yS(x,y)&=\langle\nu_E(x),\tau_i^y(y)\rangle.
        \end{split}
    \end{equation}
    Then, the first equation in \eqref{1storder} reads
    \[\nabla_i^x\varphi(\bar x)=A_{ik}(\bar x)\langle\tau_k^x(\bar x),\bar y-\bar x\rangle.\]
    The second equation instead gives \(\langle \nu_E(\bar x),\tau_i^y(\bar y)\rangle=0\), and in particular
    \[\nu_E(\bar x)=\pm \nu_F(\bar y).\]
    Actually we must have \(\nu_E(\bar x)=\nu_F(\bar y)\), since \(y\mapsto S(\bar x,y)\) attains its maximum at \(\bar y\). In particular we have \(T_{\bar x}\partial^*E=T_{\bar y}\partial^*F\) and we can choose the two frames \(\{\tau_i^x\}_{i=1}^{d-1},\{\tau_j^y\}_{j=1}^{d-1}\) so that
    \[\langle\tau_i^x(\bar x),\tau_j^y(\bar y)\rangle=\delta_{ij}.\]
    Concerning the Hessian of \(G\) at \((\bar x,\bar y)\), analogous computations to those in \cite{DePGol18} give
    \begin{equation*}
    \begin{split}
        \nabla_i^x\nabla_j^xG(\bar x,\bar y)&=\nabla_i^x\nabla_j^x\varphi(\bar x)-\nabla_i^xA_{jk}(\bar x)\langle\tau_k^x(\bar x),\bar y-\bar x\rangle + A_{jk}(\bar x)A_{ki}(\bar x)\varphi(\bar x)+A_{ij}(\bar x). \\
        \nabla_i^x\nabla_j^yG(\bar x,\bar y)&=-A_{ij}(\bar x),\\
            \nabla_i^y\nabla_j^yG(\bar x,\bar y)&=B_{ij}(\bar y).
    \end{split}
    \end{equation*}
 Since \((\bar x,\bar y)\) is a minimum point for \(G\) we have in particular that
    \begin{equation}\label{defpos2grad}
        \begin{split}
            0 &\leq (\nabla_i^x+\nabla_i^y)(\nabla_i^x+\nabla_i^y)G(\bar x,\bar y)\\
            &=\nabla_i^x\nabla_i^xG(\bar x,\bar y)+2\nabla_i^x\nabla_i^yG(\bar x,\bar y)+\nabla_i^y\nabla_i^yG(\bar x,\bar y)\\
            &= \nabla_i^x\nabla_i^x\varphi(\bar x)-\nabla_i^xA_{ik}(\bar x)\langle\tau_k^x(\bar x),\bar y-\bar x\rangle \\
            &+ A_{ik}(\bar x)A_{ki}(\bar x)\varphi(\bar x)-A_{ii}(\bar x)+B_{ii}(\bar y).\\
            \end{split}
    \end{equation}
    Now, \(A_{ii}=H_E\), \(B_{ii}=H_F\), \(\nabla_i^x\nabla_i^x=\Delta_E\), \(A_{ik}A_{ki}=|A|^2\) and by the Codazzi equations we have
    \[\nabla_i^xA_{ik}=\nabla_k^xA_{ii}=\nabla_k^xH_E,\]
    so \eqref{defpos2grad} becomes
    \[\Delta_E\varphi(\bar x)+|A(\bar x)|^2\varphi(\bar x)\ge H_{E}(\bar x)-H_{F}(\bar y)+\langle\nabla H_E(\bar x),\bar y-\bar x\rangle,\]
    as desired.
    \end{proof}


\section{Proof of the main results}\label{main results}
\subsection{Uniqueness for the prescribed mean curvature problem}\label{Uniqueness}

In this section we apply the results from Section \ref{Two Point Function} 
to \(S_E^F\) in the case in which \(E,F\) are minimizers of either \eqref{eq:unc} to prove Theorem \ref{DPG3}.
\begin{definition}
    Let \(g\in C^1(\R^d)\) be a convex function and let \(K\subseteq\R^d\). We say that an increasing function \(\omega:[0,\infty)\to [0,\infty)\) is a modulus of convexity for \(g\) on \(K\) if
    \[g(y)-g(x)-\langle Dg(x),y-x\rangle \ge \omega (|y-x|), \quad \forall x,y \in K.\]
\end{definition}
Of course, \(\omega \equiv 0\) is a modulus of convexity for any convex function. Moreover, if \(g\) is strictly convex and \(B\) is a closed ball of diameter \(D\), then \(g\) admits on \(B\) a continuous modulus of convexity \(\omega\) with \(\omega(r)>0\) for \(r>0\). Indeed, the function
\[\omega_0(r)\coloneq \min\left\{g(y)-g(x)-\langle Dg(x),y-x\rangle: x,y\in B,\ |x-y|\ge r\right\},\quad r\in(0,D],\]
is increasing, and it is strictly positive by strict convexity of \(g\) and compactness. Setting \(\omega_0(r)\coloneq\omega_0(D)\) for \(r>D\), the function
\[
 \omega(r)\coloneq \frac{1}{D}\int_0^{\min\{r,D\}}\omega_0(s)\,ds
\]
is continuous, increasing, strictly positive for \(r>0\), and \(\omega(r)\le \omega_0(r)\) for \(r\in(0,D]\).

In the case in which \(E\subseteq F\) are two minimizers of \eqref{eq:unc}, the function \(S_E^F\) satisfies also the following property:
\begin{lemma}\label{2pointmin}
    Let \(E\subseteq F\) be two minimizers of \eqref{eq:unc} with \(g\in C^{1,\alpha}(\R^d)\) convex and coercive. Let \(B\) be a closed ball containing \(F\), let \(\omega\) be a continuous modulus of convexity for \(g\) on \(B\), and let \(S\) be as previously defined. Then
        \(S\) satisfies
        \begin{equation}\label{antistab}
            LS-\partial_\nu gS\geq \omega(S)
        \end{equation}
         both in viscosity sense and in distributional sense.
\end{lemma}


\begin{remark}\label{contrast}
    Since \(\partial E\) is smooth, compact and without boundary we have that \(S\) is Lipschitz continuous. Indeed, fix \(x,z \in \partial E\) and consider \(y\in \partial F\) such that \(S(z)=\langle \nu_E(z),y-z\rangle\). Then
    \begin{equation*}
        \begin{split}
            S(x)-S(z)&\leq \langle \nu_E(x),y-x\rangle-\langle\nu_E(z),y-z\rangle \\
            &= \langle\nu_E(x)-\nu_E(z),y-x\rangle-\langle\nu_E(z),x-z\rangle \\
            &\leq (\diam F\cdot \lVert A_E\rVert_{\infty}+1)|x-z|.
        \end{split}
    \end{equation*}
    Moreover, \(C^1_c(\partial E)=C^1(\partial E)\), and, by combining Lusin's theorem and Whitney's extension theorem, \(S\) can be used as a test function.
    By \eqref{antistab}, \(S\) induces a negative second variation, in contrast to the stability inequality \eqref{stab}. Indeed, multiplying \eqref{antistab} by \(-S\) and integrating by parts we obtain
    \[\int_{\partial E}|\nabla_ES|^2+(\partial_\nu g-|A_E|^2)S^2d\H^{d-1} \leq -\int_{\partial E} \omega(S)S d\H^{d-1} \leq 0.\]
    We shall later see that this implies \(S\equiv 0\) if \(g\) is strictly convex (when \(E=F\) the conclusion holds true also when \(g\) is merely convex, see \cite{DePGol18}).
\end{remark}

\begin{proof}[Proof of Lemma \ref{2pointmin}]
    It is enough to show that \(S\) solves \eqref{antistab} in viscosity sense, since this implies that \(S\) is a solution in the sense of distributions (see \cite{ishii1995equivalence}, Theorem 1).

    Let \(\bar x\in \partial E\) and \(\varphi\in C^2(\partial E)\) be such that \(\varphi(x)-S(x)\geq \varphi(\bar x)-S(\bar x)=0\) for all \(x\in \partial E\). Moreover, let \(\bar y \in \partial F\) be such that \(S(\bar x)=S(\bar x,\bar y)\). We recall that by Lemma \ref{keycompt} we have
    \begin{equation}\label{keycompt2}
        LS(\bar x)\geq H_E(\bar x)-H_F(\bar y)+\langle \nabla H_E(\bar x),\bar y-\bar x\rangle
    \end{equation}
    in viscosity sense. Now, since \(E\) and \(F\) are two minimizers of \eqref{eq:unc} we have
    \begin{equation*}
            H_E+g=0, \quad \quad H_F+g=0
    \end{equation*}
    respectively on \(\partial E\) and \(\partial F\), and in particular \(\nabla H_E=-\nabla g\). Moreover
    \[\partial_\nu g(\bar x)\varphi(\bar x)=\langle\partial_\nu g(\bar x)\nu_E(\bar x), \bar y-\bar x \rangle.\]
    By replacing every term in \eqref{keycompt2}, and by using the fact that \(S(\bar x)\leq |\bar y-\bar x|\), we obtain
    \begin{equation*}
        \begin{split}
            \Delta_E\varphi(\bar x)+|A|^2\varphi(\bar x)-\partial_\nu g(\bar x)\varphi(\bar x)&\geq g(\bar y)-g(\bar x)-\langle\nabla g(\bar x),\bar y-\bar x\rangle -\langle\partial_\nu g(\bar x)\nu_E(\bar x),\bar y-\bar x\rangle \\
            &=g(\bar y)-g(\bar x)-\langle D g(\bar x),\bar y-\bar x\rangle \geq \omega(|\bar y-\bar x|)\geq \omega(S(\bar x)),
        \end{split}
    \end{equation*}
    which concludes the proof of \eqref{antistab}.
\end{proof}

We are now ready to prove Theorem \ref{DPG3}.
\begin{proof}[Proof of Theorem \ref{DPG3}]
    Let \(E_1,E_2\) be two minimizers of \eqref{eq:unc} of positive volume. By submodularity of the perimeter,
    \[P(E_1\cup E_2)+P(E_1\cap E_2)+\int_{E_1\cup E_2}g+\int_{E_1\cap E_2}g\le P(E_1)+P(E_2)+\int_{E_1}g+\int_{E_2}g,\]
    so that \(E_1\cup E_2\) is also a minimizer. It is thus enough to show that if \(E\subseteq F\) are two minimizers with \(|E|>0\), then \(E=F\): applied to \(E_i\subseteq E_1\cup E_2\), \(i=1,2\), this gives \(E_1=E_1\cup E_2=E_2\). If \(\min_E\F(E)<0\), the empty set is not a minimizer, hence every minimizer has positive volume, and existence is given by Theorem \ref{thm:prelim}.

    Let then \(E\subseteq F\) be two minimizers of \eqref{eq:unc} with \(|E|>0\), so that \(\partial E\neq\varnothing\). Let \(B\) be a closed ball containing \(F\) and let \(\omega\) be a continuous modulus of convexity for \(g\) on \(B\) with \(\omega(r)>0\) for \(r>0\), as constructed above.
    Testing \eqref{stab} with \(S\) we obtain
    \begin{equation}\label{stab4s}
        \int_{\partial E}|\nabla _ES|^2+(\partial_\nu g-|A|^2)S^2d\H^{d-1}\geq 0.
    \end{equation}
    However, as noted in Remark \ref{contrast} we also have
    \begin{equation}\label{antistab4s}
        \int_{\partial E}|\nabla _ES|^2+(\partial_\nu g-|A|^2)S^2d\H^{d-1}\leq -\int_{\partial E}\omega(S)Sd\H^{d-1}.
    \end{equation}
    Combining the two inequalities gives \(\int_{\partial E}\omega(S)S\,d\H^{d-1}\le 0\). Since \(S\ge 0\) is continuous and \(\omega(r)>0\) for \(r>0\), this forces \(S\equiv 0\). Then, by Lemma \ref{2pointbis} \(E=F\). In particular, \eqref{eq:unc} admits at most one minimizer of positive volume (which we also recall to be convex).
\end{proof}



\subsection{Convexity of liquid drops in the large mass regime}

As a consequence of Theorem \ref{DPG3}, we can prove that for \(V\) large enough, the energy \(\F\) admits a unique convex minimizer, under the assumption that \(g\in C^{1,\alpha}(\R^d)\) is strictly convex and coercive. The strategy will be to prove that for \(V\) large enough there exists a multiplier \(\lambda\) such that \eqref{eq:con} is equivalent to the following unconstrained problem:
\begin{equation}\tag{\(\mathcal{P}_\lambda\)}
    \min_E P(E)+\int_E(g-\lambda).
\end{equation}
\begin{lemma}\label{lem:existgroundstate}
 The problem
 \[\inf_E\frac{1}{|E|}\left(P(E)+\int_Eg\right)\eqqcolon \lambda_0\]
    admits a unique minimizer \(E\). In particular, \(0<|E|<\infty\) and \(E\) is the unique minimizer of positive volume of \((\mathcal{P}_{\lambda_0})\); the only other minimizer of \((\mathcal{P}_{\lambda_0})\) is the empty set.
\end{lemma}

\begin{proof}
    Of course \(\lambda_0<\infty\). Since \(g\) is coercive and continuous, it is bounded from below; replacing \(g\) by \(g-\min_{\R^d}g\) changes \(\lambda_0\) into \(\lambda_0-\min_{\R^d}g\) and does not change the minimizers of the above problem, nor those of \((\mathcal{P}_{\lambda_0})\). We may thus assume that \(g\ge 0\), and in particular \(\lambda_0\ge 0\). Consider a minimizing sequence \((E_n)_{n\in\N}\) such that
    \[\frac{1}{|E_n|}\left(P(E_n)+\int_{E_n}g\right) \leq \lambda_0+\frac{1}{n}\leq \lambda_0+1.\]
    Then \(|E_n|\gtrsim 1\) since otherwise, assuming (up to subsequences) that \(|E_n|\to 0\) we would have, by the isoperimetric inequality, that
    \[\frac{1}{|E_n|}\left(P(E_n)+\int_{E_n}g\right) \geq \frac{P(E_n)}{|E_n|}\gtrsim |E_n|^{-\frac{1}{d}} \to \infty.\]
    We also have that \(|E_n|\lesssim 1\). Indeed, assume by contradiction \(|E_n|\to\infty\) (up to subsequences). Since \(g\) is coercive, there exists \(R>0\) such that
    \[\Phi_g(R)=\inf_{\R^d\setminus B_R}g \geq 2(\lambda_0+2).\]
    For \(n\) large enough we would have \(|E_n\setminus B_R|\geq \frac{|E_n|}{2}\), then
    \[\frac{1}{|E_n|}\int_{E_n}g\geq \frac{1}{|E_n|}\int_{E_n\setminus B_R}g\geq 2(\lambda_0+2)\frac{|E_n|}{2}\cdot \frac{1}{|E_n|}=\lambda_0+2,\]
    which is false. So \((E_n)_{n\in\N}\) is a bounded sequence in \(BV\), which, up to subsequences, converges to some set of finite perimeter \(E\) in \(L^1_\loc\). Moreover, since \(|E_n|\approx 1\),
    \[\lambda_0+1\gtrsim P(E_n)+\int_{E_n}g\geq \Phi_g(R)|E_n\setminus B_R|.\]
    One deduces immediately from the coercivity of \(g\) that for all \(\varepsilon > 0\) there is \(R > 0\) such that
        \[\sup_{n\in \N} |E_n\setminus B_R| < \varepsilon.\]
        In other words the sequence \((E_n)_n\) is tight. Choose \(\bar{n}\in\N\) such that for all \(n \geq \bar{n}\)
        \[|(E_n\Delta E)\cap B_R|=\int_{B_R} |\chi_{E_n}-\chi_E| < \varepsilon.\]
        Then
        \begin{equation*}
        \begin{split}
        \int_{\R^d}|\chi_{E_n}-\chi_E| &= \int_{B_R}|\chi_{E_n}-\chi_E| + \int_{\R^d\setminus B_R}|\chi_{E_n}-\chi_E| \\
        &\leq \int_{B_R}|\chi_{E_n}-\chi_E| + \int_{\R^d\setminus B_R}\chi_{E_n} + \int_{\R^d\setminus B_R}\chi_{E} < \varepsilon + \varepsilon + \varepsilon = 3\varepsilon,
        \end{split}
        \end{equation*}
        which gives \(\chi_{E_n} \to \chi_{E}\) in \(L^1(\R^d)\) and, up to subsequences, almost everywhere.
    In particular \(|E_n|\to |E|\), and since \(\F\) is lower semi-continuous we have
    \[\frac{1}{|E|}\left(P(E)+\int_Eg\right)\leq \liminf_{n\to \infty}\frac{1}{|E_n|}\left(P(E_n)+\int_{E_n}g\right)\leq \lambda_0,\] hence \(E\) is a minimizer.
    Moreover, for any set \(F\) of finite perimeter with finite volume we have
    \[\frac{1}{|F|}\left(P(F)+\int_Fg\right) \geq \lambda_0 \quad \iff \quad P(F)+\int_F(g-\lambda_0)\geq 0\]
    and
    \[\frac{1}{|E|}\left(P(E)+\int_Eg\right) = \lambda_0 \quad \iff \quad P(E)+\int_E(g-\lambda_0) = 0,\]
    hence \(\min(\mathcal{P}_{\lambda_0})=0\), the minimizers of the above problem are exactly the minimizers of \((\mathcal{P}_{\lambda_0})\) of positive volume, and the empty set is also a minimizer of \((\mathcal{P}_{\lambda_0})\). Uniqueness then follows from Theorem \ref{DPG3} applied to \(g-\lambda_0\).
\end{proof}

The multiplier \(\lambda_0\) is the smallest number for which we are sure that \eqref{eq:mult} admits a minimizer of positive measure. Indeed, adapting Lemma 5.3 in \cite{CC06} to our context, we have

\begin{lemma}
    Let \(\lambda < \lambda'\) and let \(E_\lambda,E_{\lambda'}\) be the minimizers of \((\mathcal{P}_{\lambda})\) and \((\mathcal{P}_{\lambda'})\). Then \(E_\lambda \subseteq E_{\lambda'}\).
\end{lemma}
\begin{proof}
    By minimality of \(E_\lambda\) and \(E_{\lambda'}\) we have
    \begin{equation*}
        \begin{split}
            P(E_{\lambda})+\int_{E_\lambda}(g-\lambda) &\leq P(E_{\lambda}\cap E_{\lambda'})+\int_{E_{\lambda}\cap E_{\lambda'}}(g-\lambda),\\
            P(E_{\lambda'})+\int_{E_{\lambda'}}(g-\lambda') &\leq P(E_{\lambda}\cup E_{\lambda'})+\int_{E_{\lambda}\cup E_{\lambda'}}(g-\lambda').
        \end{split}
    \end{equation*}
    By sub-modularity of the perimeter and by the above inequalities we have
    \begin{equation*}
        \begin{split}
            P(E_{\lambda}\cup E_{\lambda'})+P(E_{\lambda}\cap E_{\lambda'})&\leq P(E_\lambda)+P(E_{\lambda'})\leq P(E_{\lambda}\cup E_{\lambda'})+P(E_{\lambda}\cap E_{\lambda'})\\
            &+\lambda(|E_\lambda|-|E_{\lambda}\cap E_{\lambda'}|)+\lambda'(|E_{\lambda'}|-|E_{\lambda}\cup E_{\lambda'}|)\\
            &= P(E_{\lambda}\cup E_{\lambda'})+P(E_{\lambda}\cap E_{\lambda'}) +\lambda |E_{\lambda}\setminus E_{\lambda'}|-\lambda'|E_{\lambda}\setminus E_{\lambda'}|
        \end{split}
    \end{equation*}
    which gives
    \[(\lambda'-\lambda)|E_\lambda\setminus E_{\lambda'}|\leq 0.\]
    Since \(\lambda'-\lambda > 0\) this forces \(E_\lambda\subseteq E_{\lambda'}\)
\end{proof}
 \begin{definition}
    We define the volume function \(V:[\lambda_0,\infty)\to (0,\infty)\) as follows
    \[V(\lambda)\coloneq |E_\lambda|,\] where \(E_\lambda\) is the minimizer of positive volume of \eqref{eq:mult}.
\end{definition}
This is well defined: for \(\lambda=\lambda_0\) by Lemma \ref{lem:existgroundstate}, and for \(\lambda>\lambda_0\) because \(P(E_{\lambda_0})+\int_{E_{\lambda_0}}(g-\lambda)=-(\lambda-\lambda_0)|E_{\lambda_0}|<0\), so that the minimum of \eqref{eq:mult} is negative and Theorem \ref{DPG3} applies.
As a consequence of the previous lemma we have that the function \(V\) is increasing. Actually it is strictly increasing. Indeed if that were not the case, assuming that for \(\lambda < \lambda'\) we had \(V(\lambda)=V(\lambda')\), then, since \(E_\lambda \subseteq E_{\lambda'}\) and \(|E_\lambda|=|E_{\lambda'}|\) we would have \(E_\lambda=E_{\lambda'}\). But then, by minimality for both problems, \(E_\lambda\) would have to satisfy \[H_{E_\lambda}+g=\lambda, \quad H_{E_\lambda}+g=H_{E_{\lambda'}}+g=\lambda'\] which would imply \(\lambda=\lambda'\), which is false.

\begin{lemma}
    The function \(V\) is continuous.
\end{lemma}
\begin{proof}
    Let \((\lambda_n)_{n\in\N} \subset [\lambda_0,\infty)\) be a sequence converging to \(\lambda\in [\lambda_0,\infty)\) and \((E_{\lambda_n})_{n\in\N}\) the sequence of minimizers of \((\mathcal{P}_{\lambda_n})\). We have
    \[\lambda_0\leq\bar \lambda \coloneq \sup_{n\in \N}\lambda_n<\infty.\]
    Then the sequence \((E_{\lambda_n})\) is bounded in \(BV\) since \(E_{\lambda_n}\subseteq E_{\bar \lambda}\) for all \(n\in\N\) and by the outward-minimizing property we have \(P(E_{\lambda_n})\leq P(E_{\bar \lambda})\).
    Consider any subsequence of \((E_{\lambda_n})_n\). Then by compactness it admits a further subsequence (which we still denote by \((E_{\lambda_n})_n\)) converging to some set \(F\) of finite perimeter. By lower semi-continuity of \(\F\) and by minimality of all \(E_{\lambda_n}\) we have
    \begin{equation*}
        \begin{split}
            P(F)+\int_F(g-\lambda)&\leq \liminf_{n\to \infty}P(E_{\lambda_n})+\int_{E_{\lambda_n}}(g-\lambda_n)\\
            &\leq \lim_{n\to \infty}P(G)+\int_{G}(g-\lambda_n)=P(G)+\int_G(g-\lambda)
            \end{split}
    \end{equation*}
    for every set \(G\) of finite perimeter. Moreover \(E_{\lambda_0}\subseteq E_{\lambda_n}\) for all \(n\) by the previous lemma, hence \(E_{\lambda_0}\subseteq F\) and \(|F|>0\). Then by uniqueness of minimizers of positive volume we must have \(F=E_{\lambda }\), therefore the whole sequence \((E_{\lambda_n})_n\) converges in \(L^1\) to \(E_\lambda\), and in particular
    \[V(\lambda_n)\to V(\lambda).\]
\end{proof}

\begin{lemma}
    \(V(\lambda)\to \infty\) as \(\lambda \to \infty\).
\end{lemma}
\begin{proof}
    By monotonicity of \(V\), \(\ell=\lim_{\lambda\to \infty} V(\lambda)\) exists. Assume by contradiction that \(\ell<\infty\). Then we would have
    \[P(E_\lambda)+\int_{E_\lambda}(g-\lambda)\gtrsim -\lambda.\]
    Let \[\omega(r)\coloneq \frac{1}{|B_r|}\int_{B_r}g,\quad r>0.\] By coercivity, for \(\lambda\) large enough there exists \(r>0\) such that \(\omega(r)=\frac{\lambda}{2}\). Clearly as \(\lambda \to \infty\) we have \(r\to \infty\). Then
    \[P(B_r)+\int_{B_r}(g-\lambda) = d\omega_d r^{d-1}+\omega(r)\omega_d r^d-\lambda \omega_d r^d = d\omega_d r^{d-1}-\frac{\lambda}{2}\omega_d r^d.\]
    In particular we would have that
    \[-\lambda \lesssim d\omega_dr^{d-1}-\frac{\lambda}{2}\omega_d r^d\]
    which is clearly impossible since \(r\to \infty\) as \(\lambda \to \infty\).
\end{proof}
We are now ready to prove Theorem \ref{large mass convexity}

\begin{proof}[Proof of Theorem \ref{large mass convexity}]
    For \(\lambda \in [\lambda_0,\infty)\), the function \(\lambda \mapsto V(\lambda)\) is strictly increasing, continuous and \(V(\lambda)\to \infty\) as \(\lambda \to \infty\). Then for all \(V \in [V(\lambda_0),\infty)\) there exists a unique \(\lambda \in [\lambda_0,\infty)\) such that \(V=V(\lambda)\). Then for all \(F\) such that \(|F|=V\) we have
    \[P(E_\lambda)+\int_{E_{\lambda}}g-\lambda V =P(E_{\lambda})+\int_{E_\lambda}(g-\lambda)\leq P(F)+\int_{F}(g-\lambda) =P(F)+\int_{F}g-\lambda V,\]
    that is, \(E_\lambda\) is a minimizer of \eqref{eq:con}. If \(F\) is another minimizer of \eqref{eq:con}, then equality holds above, so \(F\) is a minimizer of \eqref{eq:mult} of positive volume, and \(F=E_\lambda\) by Theorem \ref{DPG3}. Hence \(E_\lambda\) is the unique minimizer of \eqref{eq:con}, and moreover \(E_\lambda\) is convex.
\end{proof}

\subsection*{Acknowledgments} This work is based on IB's master's thesis, written under the supervision of MG and GDP (whom he thanks for their continuous support) while he was a student in the MAPPA double degree programme  between the University of Padova and Université Paris Dauphine.

IB acknowledges support from École Polytechnique, where the master's thesis internship took place, and from the Austrian Science Fund (FWF) Principal Investigator Project PAT1111025.

GDP's research is funded by the European Research Council (ERC) through CoG   101169953 ``RISE''. Views and opinions expressed are however those of the authors only and do not necessarily reflect those of the European Union or the European Research Council.

MG was partially funded by the ANR Stoiques.

\subsection*{AI statement}
The mathematical ideas and the proofs of the theorems were developed by the authors in the Spring 2026, as part of the master thesis of the first author. AI tools were used at the final stage of the preparation of the paper to proofread it  and to review  proofs and arguments.

\bibliographystyle{plain}
\bibliography{bibliography}

\end{document}